\documentclass[12pt, reqno, twoside, letterpaper]{amsart}

\usepackage{amsmath,amssymb,amsbsy,amsfonts,amsthm,latexsym,amsopn,amstext,amsxtra,euscript,amscd,stmaryrd,mathrsfs,cite,array}
\usepackage{bbm}
\usepackage{color}
\usepackage[usenames,dvipsnames,svgnames,table]{xcolor}
\usepackage{enumitem}
\usepackage{graphicx}
\usepackage{tikz-cd}
\usepackage{verbatim}
\usepackage[normalem]{ulem}
\usepackage[T1]{fontenc}
\usepackage[utf8]{inputenc}

\usepackage[text={6.25in,9.5in},centering]{geometry}
\usepackage{setspace}

\usepackage[colorinlistoftodos]{todonotes}
\definecolor{lnkref}{RGB}{36,84,168}     % cobalt blue: theorems, sections, pages
\definecolor{lnkeq}{RGB}{18,128,128}     % teal: equation numbers
\definecolor{lnkcite}{RGB}{110,58,160}   % violet: citations
\definecolor{lnkurl}{RGB}{28,128,84}     % green: URLs
\definecolor{lnkback}{RGB}{118,138,166}  % cool gray-blue: back-references in the bibliography
\usepackage[colorlinks,linkcolor=lnkref,anchorcolor=lnkref,
citecolor=lnkcite,urlcolor=lnkurl,filecolor=lnkurl,backref=page]{hyperref}
\hypersetup{breaklinks=true}
\makeatletter
\let\hexagon@eqref\eqref
\renewcommand{\eqref}[1]{{\hypersetup{linkcolor=lnkeq}\hexagon@eqref{#1}}}
\makeatother

\renewcommand*{\backref}[1]{}
\renewcommand*{\backrefalt}[4]{%
    \hypersetup{linkcolor=lnkback}\textcolor{lnkback}{%
    \ifcase #1 (Not cited.)%
    \or        (p.\,#2)%
    \else      (pp.\,#2)%
    \fi}}

\usepackage[section]{placeins}
\usepackage{etoolbox}
\usepackage{needspace}

\makeatletter
\def\section{\@startsection{section}{1}%
  \z@{1.2\linespacing\@plus\linespacing}{.5\linespacing}%
  {\normalfont\large\scshape\centering}}
\newcommand{\restore@headskip}{\if@nobreak\vskip\medskipamount\fi}
\pretocmd{\@thm}{\restore@headskip}{}{}
\AtBeginEnvironment{proof}{\restore@headskip}
\pretocmd{\section}{\par\Needspace*{4\baselineskip}}{}{}
\pretocmd{\subsection}{\par\Needspace*{3\baselineskip}}{}{}
\makeatother

\newtheoremstyle{customthm}
{1em}                    % ABOVESPACE
{1em}                    % BELOWSPACE
{\itshape}               % BODYFONT
{}                       % INDENT
{\scshape}               % HEADFONT
{.}                      % HEADPUNCT
{5pt plus 1pt minus 1pt} % HEADSPACE
{}                       % CUSTOM-HEAD-SPEC
\newtheoremstyle{customdef}
{1em}{1em}{\normalfont}{}{\scshape}{.}{5pt plus 1pt minus 1pt}{}

\theoremstyle{customthm}
\newtheorem{theorem}[subsubsection]{Theorem}

\newtheorem{lemma}[subsubsection]{Lemma}
\newtheorem{corollary}[subsubsection]{Corollary}

\theoremstyle{customdef}
\newtheorem{definition}[subsubsection]{Definition}
\newtheorem{example}[subsubsection]{Example}
\newtheorem{remark}[subsubsection]{Remark}

\newif\ifdraft
\drafttrue
\draftfalse % switch to \drafttrue to show the tasks

\renewcommand{\leq}{\ensuremath{\leqslant}}
\renewcommand{\geq}{\ensuremath{\geqslant}}

\DeclareMathOperator{\Hdg}{Hdg}

\DeclareMathOperator{\Lie}{Lie}

\DeclareMathOperator{\Spec}{Spec}

\DeclareMathOperator{\Pic}{Pic}
\DeclareMathOperator{\Sym}{Sym}

\DeclareMathOperator{\im}{im}

\DeclareMathOperator{\GL}{GL}

\DeclareMathOperator{\ev}{ev}

\newcommand{\bZ}{\mathbb{Z}}
\newcommand{\bQ}{\mathbb{Q}}
\newcommand{\bR}{\mathbb{R}}
\newcommand{\bC}{\mathbb{C}}

\newcommand{\bF}{\mathbb{F}}
\newcommand{\bG}{\mathbb{G}}
\newcommand{\bk}{\Bbbk}

\newcommand{\cG}{\mathcal{G}}

\newcommand{\cA}{\mathcal{A}}

\newcommand{\cH}{\mathcal{H}}
\newcommand{\cW}{\mathcal{W}}

\newcommand{\cO}{\mathcal{O}}
\newcommand{\cM}{\mathcal{M}}

\newcommand{\cF}{\mathcal{F}}

\newcommand{\pr}{\mathrm{pr}} % projections of products
\newcommand{\an}{\mathrm{an}}
\newcommand{\dt}{{\mathrm t}}
\newcommand{\dd}{{\mathrm d}} % superscript for duals: A^\dt, \phi^\dt
\newcommand{\tor}{\mathrm{tor}}

\newcommand{\defn}[1]{\textbf{#1}} % defined terms
\renewcommand{\H}{\mathrm{H}}

\newcommand{\bP}{\mathbb{P}}
\newcommand{\bA}{\mathbb{A}}
\newcommand{\bV}{\mathbb{V}}
\newcommand{\bU}{\mathbb{U}}
\newcommand{\cY}{\mathcal{Y}}

\newcommand{\cP}{\mathcal{P}}

\newcommand{\cK}{\mathcal{K}}
\newcommand{\fd}{\mathfrak{d}}

\newcommand{\nat}{\natural}
\newcommand{\dR}{\mathrm{dR}}

\newcommand{\Ga}{\bG_{\mathrm{a}}}

\newcommand{\del}{\partial}
\newcommand{\tdel}{\widetilde{\partial}}
\DeclareMathOperator{\htt}{ht}
\DeclareMathOperator{\Tr}{Tr}

\DeclareMathOperator{\id}{id}
\DeclareMathOperator{\dv}{div}

\DeclareMathOperator{\Wr}{Wr}
\usetikzlibrary{calc,intersections}

\numberwithin{equation}{subsection}
\makeatletter
\newcounter{savedsection}
\newcommand{\appendixtopart}{\par
  \setcounter{savedsection}{\value{section}}%
  \setcounter{section}{0}\setcounter{subsection}{0}%
  \let\sectionname\appendixname
  \renewcommand{\thesection}{\Alph{section}}%
  \renewcommand{\theHsection}{\Alph{section}.\arabic{savedsection}}}
\newcommand{\closeappendixtopart}{\clearpage % flush deferred TOC entries before renumbering
  \let\sectionname\@empty
  \renewcommand{\thesection}{\arabic{section}}%
  \renewcommand{\theHsection}{\arabic{section}}%
  \setcounter{section}{\value{savedsection}}}
\makeatother
\makeatletter
\newif\iftbd
\tbdtrue
\definecolor{tbdblue}{RGB}{0,84,199}
\newcommand{\tbdsuit}{\ensuremath{\spadesuit}}
\newcommand{\tbd@print}[1]{%
  {\normalfont\sffamily\small\color{tbdblue}[\tbdsuit\ TBD: #1]}%
}
\DeclareRobustCommand{\tbd}{%
  \iftbd \expandafter\tbd@print \else \expandafter\@gobble \fi
}
\makeatother

\begin{document}

\title[Polynomial UBC via differential algebra]{Differential algebra and rational torsion points on abelian varieties}
\author{Chenxin Huang}
%\address{}
%\email{}
%\keywords{}
%\subjclass[2020]{}
\date{\today}

\begin{abstract}
We give a new proof of the Uniform Boundedness Conjecture for traceless abelian varieties with good reduction everywhere over a function field of characteristic 0. The bound that we obtain is polynomial in the genus of the base curve. Combined with the results of Gao--Gu, this gives a polynomial bound for all traceless abelian varieties. The proof is differential-algebraic in nature, inspired by the work of Buium and Hrushovski--Pillay on the geometric Mordell--Lang conjecture.
\end{abstract}

\maketitle
\tableofcontents

\section{Introduction}\label{sec:intro}
In this note, we provide a new proof of the Uniform Boundedness Conjecture for traceless abelian varieties \textbf{with everywhere good reduction} over function fields of characteristic 0. The general case of this conjecture was proved by Looper--Yap \cite{LY26} with inexplicit bounds, and by Gao--Gu \cite{GG26} with explicit bounds. We refer the reader to the introduction of these works for the history of this conjecture.

The explicit bound in \cite[Theorem~1.3]{GG26} depends \textbf{polynomially} on the genus of the base curve \emph{when no factor of the abelian variety has everywhere good reduction}. In the presence of a factor with everywhere good reduction, the bound there is super-exponential. The bound was improved in \cite{Gu26} but is still super-exponential. Our new proof gives a polynomial bound in this case, and hence the bound in the Uniform Boundedness Conjecture always depends polynomially on the genus of the base curve.

\subsection{The result}

Let $K=\bk(B)$ be the function field of a smooth projective curve $B$ over an algebraically closed field $\bk$ of characteristic 0. We say that an abelian variety $A$ over $K$ has \textbf{everywhere good reduction} if $A$ is the generic fiber of an abelian scheme $\cA$ over $B$.
\begin{theorem}\label{thm:main}
    There exists a constant $c(g)> 0$ with the following property. For every abelian variety $A$ of dimension $g$ with everywhere good reduction over $K$ and with $\Tr_{K/\bk}(A)=0$, we have
    \[\# A(K)_\tor\leq c(g)(g(B)+1)^{8g}.\]
\end{theorem}
Combined with \cite[Theorem~1.3]{GG26}, this gives a polynomial bound in the Uniform Boundedness Conjecture for all traceless abelian varieties.
\begin{corollary}
  There exists a constant $c'(g)> 0$ with the following property. For every abelian variety $A$ of dimension $g$ over $K$ with $\Tr_{K/\bk}(A)=0$, we have
    \[\# A(K)_\tor\leq c'(g)(g(B)+1)^{16g}.\]
\end{corollary}
\begin{proof}
Let $A_0\subset A$ be the maximal abelian subvariety with everywhere good reduction over $K$. We denote its dimension by $g_0$. Then $A/A_0$ has no $K$-factor with everywhere good reduction over $K$. Hence by \cite[Theorem~1.3]{GG26}, there is a constant $c_1(g-g_0)$ such that
\[\#(A/A_0)(K)_\tor\leq c_1(g-g_0)(g(B)+1)^{16(g-g_0)}.\]
By Theorem~\ref{thm:main}, we have 
\[\#A_0(K)_\tor\leq c(g_0)(g(B)+1)^{8g_0}.\]
So we have \begin{align*}
  \# A(K)_\tor&\leq \#(A/A_0)(K)_\tor\cdot \#A_0(K)_\tor\\
  &\leq c_1(g-g_0)c(g_0)(g(B)+1)^{16(g-g_0)+8g_0}\\
  &\leq c'(g)(g(B)+1)^{16g},
\end{align*}
where $c'(g):=\max_{0\leq j\leq g}{c_1(g-j)c(j)}$.
\end{proof}
\subsection{Proof strategy}
By the Lefschetz principle, it suffices to treat the case $\bk=\bC$. Consider the extension of $A$ to an abelian scheme $\cA$ over $B$ and let $b\in B$ be a base point. Let $\bV:=\H_1(\cA_b(\bC),\bZ)$ be the first homology of the fiber of $\cA$ at $b$, which has an action of the fundamental group $\pi_1(B,b)$. In other words, it is a local system over $B$. 

A rational torsion point of $A$, which extends to a section of $\cA$, is a flat section of the local system $\bV_\bR/\bV$ of real tori. However, in this real-analytic setting it is hard to leverage the rationality of the sections, although some progress towards the Uniform Boundedness Conjecture has been made in this direction in \cite{JSX26}. 

The key is to shift the point of view and consider the de Rham setting. The torsion points are also flat sections of the local system $\bV_\bC/\bV$ of complex tori, but now $\bV_\bC/\bV$ is the fiber of the \textbf{universal vectorial extension} $\cA^\nat$ of $\cA$ at $b$. Following Buium \cite{Bui92}, the universal vectorial extension is a differential algebraic group, and a rational torsion point is still a flat section in some natural sense. The idea that torsion points over a function field are solutions of differential equations goes back to Manin's proof \cite{Man63} of the Mordell conjecture over function fields. 

Now the question becomes one of counting solutions of differential equations, and one can use the B\'ezout inequality in differential algebraic geometry, as in the work of Buium \cite{Bui93} and Hrushovski--Pillay \cite{HP00} on the geometric Mordell--Lang conjecture. We will use the B\'ezout inequality of Binyamini \cite{Bin17}, which improves the bounds of Hrushovski--Pillay.

The key finiteness input needed to apply the B\'ezout inequality comes from the fact that the rational torsion sections lift to a set of bounded height in $\cA^\nat$ under a suitable projective embedding. The bounded height condition can in turn be expressed as a differential algebraic condition via the Wronskian. This parallels the work of Chatzidakis--Hrushovski \cite{CH08} on the geometric dynamical Northcott property in the setting of difference fields.

\begin{remark}
  With some modifications, one can obtain similar results over function fields of positive characteristic, just as the geometric Mordell--Lang conjecture was previously proved over function fields of both characteristic 0 and characteristic $p$ using similar differential algebraic ideas. We will treat this in a separate work.
\end{remark}

\paragraph*{\textbf{Acknowledgement}}
This work grew out of \cite{GG26}, and the author thanks Kaiyuan Gu and Ziyang Gao for their constant correspondence. The author also thanks Micha\l{} Szachniewicz, whose model theory course and reading seminars at Harvard University introduced the author to differential algebra.
\paragraph*{\textbf{AI disclosure}}
This work was partially inspired by an extension, proposed by a large language model, of an ongoing project of the author with Jit Wu Yap. Large language models were used for literature search, for checking details of the arguments, and for language polishing. The text of this paper was written entirely by the author, who takes full responsibility for its content.

\section{Counting rational solutions of bounded height}\label{sec:count}
This section is purely differential algebraic. We bound the number of rational solutions of algebraic differential equations of bounded height over a function field. The key is to translate the bounded height condition into the vanishing of a Wronskian, and then apply the B\'ezout inequality of Binyamini \cite{Bin17}. 

Let $K=\bC(B)$ be the function field of a smooth projective curve $B$ of genus $\beta$ over $\bC$. We fix a non-constant function $t\in \bC(B)$ for the rest of the paper, and endow $K$ with the unique derivation $\partial$ such that $\partial(t)=1$. Explicitly, it is given by $\partial(u)=\dd u/\dd t$ for $u\in K$ as a quotient of two rational differential forms on $B$.
\subsection{Height and the Wronskian}\label{subsec:wr}
For a non-zero $u\in K$ we denote by $(u)_\infty$ its divisor of poles and by $(u)_0$ its divisor of zeros, and we call
\[\htt(u)=\deg(u)_\infty\] the \textbf{height} of $u$. We put $\htt(0)=0$. 
The goal of this subsection is to translate the condition of rationality and of bounded height into a differential equation. We first construct a finite-dimensional subspace containing elements of bounded height.

For a divisor $\fd$ on $B$, we write \[K(\fd)=\H^0(B,\cO_B(\fd))=\{u\in K\mid u=0\ \text{or}\ \dv(u)+\fd\geq 0\}.\]
Let $K_\fd\subset K$ be the set of elements of the form $p_0/q_0$ with $p_0,q_0\in K(\fd)$ and $q_0\neq 0$.

\begin{lemma}\label{lem:ht-containment}
  Suppose that $\fd$ is an effective divisor of degree $d+\beta$ for some integer $d\geq 0$. Then
  \[\{y\in K:\htt(y)\leq d\}\subseteq K_\fd.\]
\end{lemma}
\begin{proof}
  Since $\fd$ is effective, $0\in K_\fd$. Let $y\in K$ be non-zero with $\htt(y)\leq d$. The divisor $\fd-(y)_\infty$ has degree at least $\beta$. Hence by the Riemann--Roch theorem, there is a non-zero $q_0\in K(\fd-(y)_\infty)\subseteq K(\fd)$. Then $p_0:=yq_0$ satisfies $\dv(p_0)+\fd=(y)_0-(y)_\infty+\dv(q_0)+\fd\geq (y)_0\geq 0$, so $p_0\in K(\fd)$.
\end{proof}
\begin{remark}
  Conversely, it is easy to show that $K_\fd\subseteq\{y\in K:\htt(y)\leq d+\beta\}$. So $K_\fd$ is almost equal to the set of elements of height bounded by $d$.
\end{remark}
The condition of lying in $K_\fd$ can be expressed by a differential equation given by the Wronskian.

\begin{definition}
  Let $(L,\partial_L)$ be a differential field. The \textbf{Wronskian} of $v_1,\dots,v_n\in L$ is 
  \[\Wr(v_1,\dots,v_n)=\det(\partial_L^k v_j)_{0\leq k\leq n-1, 1\leq j\leq n}\in L.\]
\end{definition}
The Wronskian is classically used to detect linear dependence.
\begin{lemma}[{\cite[Lemma~1.12]{PS03}}]\label{lem:wr-lin-dep}
Let $(L,\partial_L)$ be a differential field with field of constants $L^{\partial_L}$. Elements $v_1,\dots,v_n$ of $L$ are linearly dependent over $L^{\partial_L}$ if and only if $\Wr(v_1,\dots,v_n)=0$.
\end{lemma}

Let $u_1,\dots,u_r$ be a basis of $K(\fd)$. For an element $x$ of a differential field extension $(L,\del_L)$ of $(K,\del)$, put
\[\Wr_\fd(x)=\Wr(u_1,\dots,u_r,xu_1,\dots,xu_r)\in L.\]
It is a polynomial in $x,\partial_L x,\dots,\partial_L^{2r-1}x$ with coefficients in $K$.

\begin{lemma}\label{lem:wr_contain}
Let $(L,\partial_L)$ be a differential field extension of $(K,\partial)$ whose field of constants is $\bC$ and let $x\in L$. Then $\Wr_\fd(x)=0$ if and only if $x\in K_\fd$.
\end{lemma}
\begin{proof}
  By Lemma~\ref{lem:wr-lin-dep}, $\Wr_\fd(x)=0$ if and only if there are constants $a_i,b_j\in \bC$ such that \[\sum_{i=1}^ra_iu_i+\sum_{j=1}^rb_j u_jx=0.\]
 Since the $u_i$'s are linearly independent over $\bC$, we have $\sum_{j=1}^rb_j u_j\neq 0$. Then we can take $p_0=\sum_{i=1}^ra_iu_i$ and $q_0=\sum_{j=1}^rb_j u_j$, so that $x=-p_0/q_0\in K_\fd$. The converse direction is clear.
\end{proof}

The order of the Wronskian is $2r-1$ if there are no other constraints. We will show below that in the presence of an affine differential system, the order of the Wronskian is actually 0.
\subsection{Affine differential systems over function fields}
Later we will consider flat sections on a $D$-variety, which on an affine chart can be concretely written as a system of algebraic differential equations. These affine models are the subject of this subsection.

Let $N\geq 1$ and $D\geq 1$ be integers and let $x=(x_1,\dots,x_N)$ be a tuple of variables. A typical affine variety in $\bA^N_K$ is of the form \[Y=\{y\in \bA^N_K\mid Q_1(y)=0,\dots,Q_s(y)=0, G(y)\neq 0\}.\]We will consider the points of $Y$ satisfying algebraic differential equations. 

\begin{definition}
  An \defn{affine differential system} over $K$ in $N$ variables of degree at most $D$ is a tuple
  \[\cY=(Q_1,\dots,Q_s;G;F_1,\dots,F_N)\]
  of polynomials in $K[x]$ of degree at most $D$, with $G\neq 0$.

  Let $(L,\partial_L)$ be a differential field extension of $(K,\partial)$. We define the \textbf{solution set} of $\cY$ in $L$ to be
  \[
  \cY(L):=\left\{\, y=(y_1,\dots,y_N)\in L^N \;\middle|\;
  \begin{aligned}
    &Q_j(y)=0, && 1\leq j\leq s,\\
    &G(y)\neq 0, && \\
    &G(y)\,\partial_L y_i=F_i(y), && 1\leq i\leq N
  \end{aligned}
  \,\right\}.
  \]
\end{definition}
Given an affine differential system $\cY=(Q_1,\dots,Q_s;G;F_1,\dots,F_N)$, one can extend the derivation on $K$ to the ring $K[x][1/G]$ by setting
\[\tdel=\del^\mathrm{c}+\sum_{i=1}^N \frac{F_i}{G}\frac{\del}{\del x_i},\]
where $\del^\mathrm{c}$ applies $\del$ to the coefficients of a polynomial. The following lemma computes the iterates of this derivation.

\begin{lemma}\label{lem:iter}
For every $i\leq N$ and every $k\geq 0$, there is a polynomial $P_{i,k}\in K[x]$ with $\deg P_{i,k}\leq 1+2kD$ such that
\[\tdel^k x_i=\frac{P_{i,k}}{G^{2k}}.\]
\end{lemma}
\begin{proof}
  For brevity of notation, for every $P\in K[x]$, we set 
  \[E(P)=G\del^{\mathrm{c}}P+\sum_{i=1}^N F_i\frac{\del P}{\del x_i}.\]
  This is a polynomial of degree at most $\deg P+D$ and we have $\tdel P=E(P)/G$. So by the Leibniz rule, we have
  \[\tdel\left(\frac{P}{G^a}\right)=\frac{GE(P)-aPE(G)}{G^{a+2}},\]
  whose numerator has degree at most $\deg P+2D$. Now inductively define
  \[P_{i,0}=x_i,\qquad P_{i,k+1}=G\,E(P_{i,k})-2k\,P_{i,k}\,E(G).\]
  We then have $\tdel^k x_i=P_{i,k}/G^{2k}$. 
\end{proof}
This allows us to give an exact formula for the Wronskian.
\begin{lemma}\label{lem:wr_red}
  Let $d,\fd,r$ be as in Subsection~\ref{subsec:wr}. For every $i\leq N$ there is a polynomial $w_i\in K[x]$ with $\deg w_i\leq 4Dr^2$ satisfying the following property. Let $(L,\del_L)$ be a differential field extension of $(K,\del)$ and let $y\in L^N$ with $G(y)\neq 0$ and $G(y)\del_L y_i=F_i(y)$ for all $i$. Then
  \[\Wr_\fd(y_i)=\frac{w_i(y)}{G(y)^{2r(2r-1)}}.\]
\end{lemma}
In particular, $\Wr_\fd(y_i)=0$ if and only if $w_i(y)=0$.
\begin{proof}
  The evaluation map 
  \[\ev_y: K[x][1/G]\rightarrow L\]
  sending $x_i$ to $y_i$ is a map of differential rings. So by Lemma~\ref{lem:iter} we have 
  \[\del_L^ky_i=\frac{P_{i,k}(y)}{G(y)^{2k}}.\]
  By the Leibniz rule, we have
  \begin{align*}
    \del_L^k(y_iu_j)&=\sum_{l=0}^k\binom{k}{l}\frac{P_{i,l}(y)}{G(y)^{2l}}\,\del_L^{k-l}u_j\\
    &=\frac{\sum_{l=0}^k\binom{k}{l}P_{i,l}(y)\,G(y)^{2(k-l)}\,\del_L^{k-l}u_j}{G(y)^{2k}},
  \end{align*}
  whose numerator is a polynomial of degree at most $1+2lD+2(k-l)D=1+2Dk$. So the Wronskian $\Wr_\fd(y_i)=\Wr(u_1,\dots,u_r,y_iu_1,\dots,y_iu_r)$ is of the form 
  \[\frac{w_i(y)}{G(y)^{\sum_{k=0}^{2r-1}2k}}=\frac{w_i(y)}{G(y)^{2r(2r-1)}},\]
  whose numerator is a polynomial of degree at most
  \[\sum_{k=0}^{2r-1}(1+2kD)=2r+2r(2r-1)D\leq 4Dr^2.\]
\end{proof}
\subsection{B\'ezout inequality and counting}
We now turn to the main objects to be counted in this section. Fix an effective divisor $\fd$ of degree $d+\beta$ for some integer $d\geq 0$. For an affine differential system $\cY$ in $N$ variables, we consider the set $\cY(K)\cap K_\fd^N$. By Lemma~\ref{lem:ht-containment}, this set contains the elements of $\cY(K)$ of height bounded by $d$.

We will use Binyamini's B\'ezout inequality to bound this set. Let $(\cK,\del_{\cK})$ be a differentially closed field of characteristic 0. 
\begin{theorem}[{\cite[Theorem~7]{Bin17}}]\label{thm:bin}
  Let $M\subset \cK^N$ be a non-empty Zariski open subset and let $Y'\subset M\times \cK^N$ be a Zariski closed subset such that the set $\{x\in M\mid (x,\del_{\cK}x)\in Y'\}$ is finite. 
  
  Let $0\leq k\leq 2N$ and let $e_1,\dots,e_k$ and $e$ be positive integers with $e_j\leq e$ for all $j$. Suppose that:
  \begin{enumerate}
    \item There are polynomials $P_1,\dots,P_k\in \cK[\xi,\xi']$ with $\deg P_j\leq e_j$ whose common zero locus in $M\times \cK^N$ has pure codimension $k$ and contains $Y'$.
    \item The set $Y'$ is the common zero locus in $M\times \cK^N$ of a family of polynomials of degree at most $e$.
  \end{enumerate}
Then we have
\[\#\{x\in M\mid (x,\del_{\cK}x)\in Y'\}\leq \frac{E_{2N,k}}{(2N)!}\,e_1\cdots e_k\,e^{2N-k}\]
for an explicit constant $E_{2N,k}$ depending only on $N$ and $k$.
\end{theorem}
\begin{proof}
  The statement in \cite[Theorem~7]{Bin17} is formulated in terms of Newton polytopes in the spirit of the Bernstein--Kushnirenko--Khovanskii theorem. We provide the translation here. The Newton polytope of a polynomial is the convex hull of its set of exponents. Let $\Delta^{\mathrm{std}}\subset \bR^{2N}$ be the standard simplex. We take $\Delta_j=e_j\Delta^{\mathrm{std}}$ for all $j$ and $\Delta=e\Delta^{\mathrm{std}}$. The condition that a polynomial has degree at most $e_j$ (resp. $e$) is equivalent to its Newton polytope being contained in $\Delta_j$ (resp. $\Delta$). Then \cite[eq.(10)]{Bin17} gives
  \[\#\{x\in M\mid (x,\del_{\cK}x)\in Y'\}\leq E_{2N,k}V(\Delta_1,\dots,\Delta_k,\underbrace{\Delta,\dots,\Delta}_{2N-k\text{ times}}),\]
  where $V(\Delta_1,\dots,\Delta_k,\underbrace{\Delta,\dots,\Delta}_{2N-k\text{ times}})$ is the mixed volume \cite[eq.(4)]{Bin17} and 
  \[E_{2N,k}=\sum_{j=k}^{2N}(4N)^{2N-j}(2N)!\,(2N-k+2)^{(2N-k)(2N-k+1)/2}.\]
  By the multilinearity of mixed volumes, we have
  \begin{align*}
    V(\Delta_1,\dots,\Delta_k,\underbrace{\Delta,\dots,\Delta}_{2N-k\text{ times}})
    &=e_1\cdots e_k\,e^{2N-k}\,V(\underbrace{\Delta^{\mathrm{std}},\dots,\Delta^{\mathrm{std}}}_{2N\text{ times}})\\
    &=e_1\cdots e_k\,e^{2N-k}\operatorname{Vol}(\Delta^{\mathrm{std}})\\
    &=\frac{1}{(2N)!}\,e_1\cdots e_k\,e^{2N-k}.
  \end{align*}
\end{proof}
We now apply this theorem to count rational solutions of small height.
\begin{theorem}\label{thm:count}
  Let $\cY$ be an affine differential system in $N$ variables of degree at most $D$. Suppose that the affine variety $Y\subset \bA^N_K$ attached to $\cY$ has pure dimension $n$. If the set $\cY(K)\cap K_\fd^N$ is finite, then
  \[\#\left(\cY(K)\cap K_\fd^N\right)\leq \frac{E_{2N,2N-n}}{(2N)!}\,(D+1)^{2N-n}\,(4D)^n\,(d+\beta+1)^{2n}.\]
\end{theorem}
The number of variables $N$ and the degree $D$ will be bounded by an absolute constant in our application, while $d$ and $\beta$ vary. The polynomial dependence on $\beta$ is the source of our polynomial bound on rational torsion.
\begin{proof}
  Let $(\cK,\del_\cK)$ be a differential closure of $(K,\del)$, whose field of constants is still $\bC$. Let $r$ and $w_1,\dots,w_N\in K[x]$ be as in Lemma~\ref{lem:wr_red}. We put $M=\{\xi\in \cK^N\mid G(\xi)\neq 0\}$ and we let $Y'\subset M\times \cK^N$ be defined by the equations
  \begin{equation}\label{eq:Yprime}
    Q_j(\xi)=0\quad (j\leq s),\qquad G(\xi)\,\xi_i'-F_i(\xi)=0\quad (i\leq N),\qquad w_i(\xi)=0\quad (i\leq N).
  \end{equation}
  By Lemma~\ref{lem:wr_contain} and Lemma~\ref{lem:wr_red}, we have
  \[\cY(K)\cap K_\fd^N=\{x\in M\mid (x,\del_{\cK}x)\in Y'\}.\]
  To apply Theorem~\ref{thm:bin}, we need to verify the conditions of that theorem and bound the degrees of the defining equations of $Y'$.

  The polynomials in \eqref{eq:Yprime} have degrees at most $D$, $D+1$ and $4Dr^2$, respectively. By the Riemann--Roch theorem, we have $r\leq \deg\fd+1=d+\beta+1$; hence we can take $e=4D(d+\beta+1)^2$ and condition (2) in Theorem~\ref{thm:bin} holds with this $e$. 

  Since $Y$ has pure dimension $n$, there are polynomials $Q'_1,\dots,Q'_{N-n}\in\operatorname{span}_{\cK}(Q_1,\dots,Q_s)$ whose common zero locus in $M$ has pure codimension $N-n$. Consider now the $2N-n$ polynomials
  \[Q'_1(\xi),\ \dots,\ Q'_{N-n}(\xi),\qquad G(\xi)\,\xi_1'-F_1(\xi),\ \dots,\ G(\xi)\,\xi_N'-F_N(\xi).\]
  Their common zero locus is the graph of the morphism 
  \[\frac{F}{G}:\{\xi\in M\mid Q'_1(\xi)=0,\ \dots,\ Q'_{N-n}(\xi)=0\}\rightarrow \cK^N\]
  and hence has pure codimension $2N-n$ and contains $Y'$. The desired bound then follows from Theorem~\ref{thm:bin} since each of the $2N-n$ polynomials above has degree at most $D+1$.
\end{proof}

\section{The universal vectorial extension}
In this section, we recall the theory of universal vectorial extensions of abelian varieties. The key point is that torsion sections lift to flat sections of the universal vectorial extension, hence are defined by solutions of algebraic differential equations. In later sections, we will write the equations in affine charts and apply the counting theorem we obtained in the previous section.

\subsection{Definition and basic properties}

Let $\cA\rightarrow S$ be an abelian scheme, whose dual is denoted by $\cA^\dt$. A \textbf{vectorial extension} of $\cA$ is a commutative group scheme over $S$ which is an extension of $\cA$ by a vector group scheme over $S$. By a vector group scheme, we mean a scheme of the form $\Spec_S\Sym(\cW^\vee)$, where $\cW$ is a vector bundle over $S$. A section $S\rightarrow \Spec_S\Sym(\cW^\vee)$ of this vector group scheme is the same as a map of sheaves $\cW^\vee\rightarrow \cO_S$, hence a map of sheaves $\cO_S\rightarrow \cW$. So the sheaf of sections of $\Spec_S\Sym(\cW^\vee)$ is $\cW$, and we will use the notation $\cW$ to denote both the sheaf and the vector group scheme.

By Mazur--Messing \cite[Chap. I,~(1.9) and (1.10)]{MM74}, there is a \textbf{universal vectorial extension} $\cA^\nat$ fitting into an exact sequence of commutative group schemes over $S$
\[0\longrightarrow \omega_{\cA^\dt/S}\longrightarrow \cA^\nat\longrightarrow\cA\longrightarrow 0,\]
where $\omega_{\cA^\dt/S}=\Lie(\cA^\dt/S)^\vee$ is the sheaf of invariant differentials on $\cA^\dt$. The universality means that for every vectorial extension
\[0\longrightarrow \cW\longrightarrow \cG\longrightarrow\cA\longrightarrow 0,\]
there is a unique map $\omega_{\cA^\dt/S}\rightarrow \cW$ making $\cG$ the pushout of $\cA^\nat$ along this map.

For readers unfamiliar with this theory, we give some explanations of this construction.
\begin{enumerate}
  \item First consider the case when $S=\Spec k$. An extension of $A$ by $\Ga$ is classified by $\H^1(A,\cO_A)\cong \Lie(A^\dt)$. In other words, the extension class is given by an element of $\Lie(A^\dt)$, hence a ring homomorphism $k[T]\rightarrow \Sym\Lie(A^\dt)=\Sym\omega_{A^\dt}^\vee$ which corresponds to a map of schemes $\Spec \Sym\omega_{A^\dt}^\vee\rightarrow \Spec k[T]=\Ga$. This explains why the vector part of $A^\nat$ is $\omega_{A^\dt}$.
  \item The Lie algebra of $\cA^\nat$ is naturally identified with $\cH^1_{\dR}(\cA^\dt/S)$, and the Lie algebra of the exact sequence defining $\cA^\nat$
  \[0\longrightarrow \omega_{\cA^\dt/S}\longrightarrow \Lie(\cA^\nat/S)\longrightarrow\Lie(\cA/S)\longrightarrow 0\]
  is identified with the Hodge filtration on $\cH^1_{\dR}(\cA^\dt/S)$:
  \[0\longrightarrow \omega_{\cA^\dt/S}\longrightarrow \cH^1_{\dR}(\cA^\dt/S)\longrightarrow \mathsf{R}^1a^\dt_{*}\cO_{\cA^\dt}\longrightarrow 0,\]
  where $a^\dt:\cA^\dt\rightarrow S$ is the structure morphism. Here we use the isomorphism $\mathsf{R}^1a^\dt_{*}\cO_{\cA^\dt}\cong \Lie(\cA/S)$, which is a family version of the isomorphism $\H^1(A^\dt,\cO_{A^\dt})\cong \Lie((A^\dt)^\dt)=\Lie(A)$.
  \item Mazur and Messing \cite[Chap. I,~(2.6.7) and (3.2.3)]{MM74} show that $\cA^\nat$ is the de Rham moduli space of pairs $(L,\nabla)$, where $L$ is a line bundle on $\cA^\dt$ algebraically equivalent to zero and $\nabla$ is an integrable connection on $L$ relative to the base. The map $\cA^\nat\rightarrow \cA=\Pic^0_{\cA^\dt/S}$ is the forgetful map, and its fibers are torsors under $\omega_{\cA^\dt/S}$. This explains the identification of $\Lie(\cA^\nat/S)$ in (2).
\end{enumerate}

A vector group does not have any non-trivial torsion points. Hence a torsion section $P:S\rightarrow \cA$ of $\cA$ lifts uniquely to a torsion section $P^\nat:S\rightarrow \cA^\nat$. This is an easy but crucial property, since $P^\nat$ is defined by algebraic differential equations, as we explain below.

\subsection{$D$-group structure}
The universal vectorial extension carries a canonical \textit{connection}, as its description as a de Rham moduli space shows. To state it precisely, we need to recall the notion of a $D$-group scheme, following Buium \cite{Bui92} and Bost \cite{Bos13}.

\begin{definition}
  Let $h:X\rightarrow S$ be a smooth morphism of smooth varieties. A $D$\textbf{-structure} on $X$ is a subbundle $\cF\subset T_X$ that is closed under the Lie bracket and such that the differential of $h$ induces an isomorphism $\cF\rightarrow h^* T_S$. 

  A morphism $\psi: X_1\rightarrow X_2$ between varieties with $D$-structures is \textbf{horizontal} if its differential maps $\cF_1$ into $\psi^*\cF_2$.  
\end{definition}

\begin{example}
  The isomorphism $\cF\cong h^* T_S$ means that given a global vector field on $S$, one can lift it to a global vector field on $X$. As in Section~\ref{sec:count}, let $B$ be a complex curve and let $t\in\bC(B)$ be the fixed non-constant function, which defines a derivation $\del$ on $\bC(B)$ by setting $\del(t)=1$. Choose a Zariski open subset $S\subset B$ where $\del$ is well defined. Then the derivation defines a vector field on $S$, and the $D$-structure on $X$ transfers this derivation to a derivation on $\H^0(X,\cO_X)$, which, when $X$ is relatively affine, is precisely the setting of affine differential systems after choosing coordinates and passing to the generic fiber over $\bC(B)$. Moreover, a horizontal section of $X\rightarrow S$ corresponds precisely to a solution of the affine differential system over $S$.
\end{example}
\begin{definition}
  If $X\rightarrow S$ is a group scheme, a $D$\textbf{-group structure} on $X$ is a $D$-structure on $X$ for which the multiplication $X\times_SX\rightarrow X$ is horizontal.
\end{definition}
We will explain that $\cA^\nat$ has a natural $D$-group structure from both the Betti and the de Rham points of view, and that the two correspond to each other under the Riemann--Hilbert correspondence. In the following, we assume that $S$ is a smooth connected complex algebraic variety.
\begin{enumerate}
  \item Let $s\in S(\bC)$ be a base point. Let $\bV:=\H_1(\cA_s(\bC),\bZ)$, which carries an action of $\pi_1(S,s)$ and hence is a local system over $S$. By the relative Betti--de Rham comparison, there is an isomorphism $\Lie(\cA^{\nat,\an}/S^\an)\cong \cH^1_{\dR}(\cA^{\dt,\an}/S^\an)\cong \bV\otimes_\bZ \cO_{S^\an}$. The relative exponential map thus fits into an exact sequence
  \[0\longrightarrow \bV\longrightarrow\bV\otimes_\bZ \cO_{S^\an}\longrightarrow \cA^{\nat,\an}\longrightarrow 0.\]
  Over a simply connected open subset $U\subset S^\an$, one can trivialize $\bV$ and we have an isomorphism $\cA^{\nat,\an}|_U\cong U\times \bV_\bC/\bV$. Moreover, $U\times \bV_\bR/\bV\rightarrow\cA^{\nat,\an}|_U\rightarrow \cA^{\an}|_U$ is the usual real-analytic isomorphism given by the Betti map. The $D$-structure is then given by $\cF^\an|_U=\pr_1^*T_U\subset T_{\cA^{\nat,\an}}|_U$.
  \item In the de Rham setting, the $D$-structure comes from Grothendieck's definition of a connection, which reflects the crystalline nature of connections. More precisely, let $s\in S$ and let $\Spec\bC[\epsilon]/\epsilon^2\rightarrow S$ be an infinitesimal neighbourhood of $s$. Such a datum amounts to a tangent vector of $S$ at $s$. We aim to lift it to a vector field of $\cA^\nat$ along the fiber over $s$. For every $x\in \cA^\nat|_s$, the moduli interpretation gives a line bundle $L$ on $\cA^\dt_s$ and an integrable connection $\nabla$ on $L$. There is a canonical extension of $(L,\nabla)$ to $\cA^\dt_{\Spec\bC[\epsilon]/\epsilon^2}$ via comparison with the trivial deformation of $(\cA^\dt_s,L,\nabla)$ using Taylor expansions. This gives a well-defined moduli map $\Spec\bC[\epsilon]/\epsilon^2\rightarrow \cA^\nat$, and hence a lift of the tangent vector at $s$.
\end{enumerate}
For further descriptions of the $D$-group structure on $\cA^\nat$ and the details of the above constructions, see \cite{MM74} for the crystalline nature of the universal extension, \cite[\S6.4]{Bos13} and \cite[Theorems~3.4 and~3.9]{FM24} for the algebraic $D$-group structure and its comparison with the complex uniformization, and \cite[Lemma~3.4 and Appendix~H]{BP10} for its uniqueness.

Under the Betti description, the torsion lifts lie in $U\times \bV_\bQ/\bV\subset U\times \bV_\bC/\bV$ under a trivializing isomorphism $\cA^{\nat,\an}|_U\cong U\times \bV_\bC/\bV$ and are monodromy-invariant. This is the complexification of the fact that torsion sections are leaves of the Betti foliation on $\cA^\an$. In the de Rham description, the lifts of torsion sections are horizontal sections of $\cA^\nat$ under its natural $D$-group structure, hence are solutions of algebraic differential equations.  

Let $\cA\rightarrow B$ be an abelian scheme with $B$ a smooth connected projective curve. Suppose $\sigma^\circ:B^\circ\rightarrow \cA$ is a section of $\cA$ over a non-empty open subset $B^\circ\subset B$. The N\'eron mapping property says that $\sigma^\circ$ extends uniquely to a section over $B$. A similar statement holds for horizontal sections of $\cA^\nat$.

\begin{lemma}\label{lem:extend}
  Let $\cA\rightarrow B$ be an abelian scheme with $B$ a smooth connected projective curve over $\bC$. Then a horizontal section $\sigma^\circ:B^\circ\rightarrow \cA^\nat$ over a non-empty open subset $B^\circ\subset B$ extends uniquely to a horizontal section $\sigma:B\rightarrow \cA^\nat$.
\end{lemma}

\begin{proof}
  Fix a base point $b\in B^\circ$. The horizontal section $\sigma^\circ$ corresponds to a $\pi_1(B^\circ,b)$-invariant element in $\H_1(\cA_b,\bC)/\H_1(\cA_b,\bZ)$. Since the map $\pi_1(B^\circ,b)\rightarrow\pi_1(B,b)$ is surjective, this element is also $\pi_1(B,b)$-invariant and corresponds to an analytic horizontal section $\sigma^\an:B^\an\rightarrow \cA^{\nat,\an}$. We claim that this section is algebraic. 
  
  First, the map $p^\an\circ\sigma^\an$ is algebraic, where $p:\cA^\nat\rightarrow \cA$ is the projection. Now, for each $b_0\in B\backslash B^\circ$, choose a Zariski open neighbourhood of $\sigma^\an(b_0)$ over which $\cA^\nat$ is Zariski trivial. Then $\sigma^\circ$ is given by a set of rational functions that extend analytically over $\sigma^\an(b_0)$; hence they are regular.
\end{proof}

\section{Projective models and differential systems}
In this section, we provide a projective completion of the universal vectorial extension of the universal family over the moduli space of abelian varieties. We will bound the height of torsion lifts there and fix an affine chart in which we can write down affine differential systems.

\subsection{Projective completion of the universal vectorial extension}
Let $S:=A_{g,3}$ be the fine moduli space of principally polarized abelian varieties of dimension $g$ with a level-$3$ structure, and let $\pi:\cA_g\rightarrow S$ be the universal family. Let $\Pi:\cA_g^\nat\rightarrow S$ be the universal vectorial extension of $\cA_g$. The scheme $\cA_g^\nat$ is an affine space bundle over $\cA_g$ and thus is not proper. We will compactify it by adding a hyperplane at infinity, making it a projective space bundle.

We follow the approach of Simpson \cite{Sim97}. Let $M_{\Hdg}$ be the Hodge moduli space of triples $(L,\nabla,\lambda)$, where $\lambda\in \bA^1$ is a parameter, $L$ is a line bundle on $\cA_g^\dt$ algebraically equivalent to zero, and $\nabla$ is an integrable $\lambda$-connection on $L$ relative to the base. Here, a $\lambda$-connection $\nabla$ is an $\cO_S$-linear map $\nabla:L\rightarrow \Omega^1_{\cA_g^\dt/S}\otimes_{\cO_{\cA_g^\dt}}L$ satisfying \[\nabla(fs)=\lambda \cdot\dd f\otimes s+f\nabla(s)\] for local sections $f$ of $\cO_{\cA_g^\dt}$ and $s$ of $L$. Then $\cA_g^\nat$ is the locus in $M_{\Hdg}$ where $\lambda=1$. 

Now the forgetful map \[M_{\Hdg}\rightarrow \cA_g,\quad (L,\nabla,\lambda)\mapsto L\] makes $M_{\Hdg}$ a vector bundle of rank $g+1$. The projectivization $\bP(M_{\Hdg})$ of $M_{\Hdg}$ then satisfies $\cA_g^\nat\subset\bP(M_{\Hdg})$, making it a projective completion of $\cA_g^\nat$. We denote by $\overline{\Pi}:\bP(M_{\Hdg})\rightarrow S$ the structure map. The other forgetful map \[M_{\Hdg}\rightarrow \bA^1,\quad (L,\nabla,\lambda)\mapsto \lambda\]
defines a section of the line bundle $\cO_{\bP(M_{\Hdg})}(1)$, which vanishes nowhere on $\cA_g^\nat$. Hence there is a canonical trivialization of $\cO_{\bP(M_{\Hdg})}(1)|_{\cA_g^\nat}$.

\subsection{Height bound of torsion lifts}
We fix some line bundles. Let $\omega=\det \pi_*\Omega^1_{\cA_g/S}$ be the Hodge line bundle on $S$. It is ample on $S$ \cite[Chap.~V, Theorem~2.5]{FC90}. Let $\cP_g$ be the Poincar\'e line bundle on $\cA_g\times_S \cA^\dt_g$ and let $\phi:\cA_g\xrightarrow{\sim} \cA^\dt_g$ be the universal principal polarization. We define $L=(\id,\phi)^*\cP_g$, an $S$-relatively ample line bundle on $\cA_g$.

\begin{lemma}
  There are integers $a_0,b_0,c_0\geq 1$ and $N\geq 1$ such that there is a closed immersion over $S$
  \[\iota:\bP(M_{\Hdg})\hookrightarrow \bP^N\times S\quad\text{with}\quad \iota^*\pr_1^*\cO_{\bP^N}(1)\cong \cO_{\bP(M_{\Hdg})}(a_0)\otimes p^*L^{\otimes b_0}\otimes \overline{\Pi}^*\omega^{\otimes c_0},\]
  where $p:\bP(M_{\Hdg})\rightarrow \cA_g$ is the bundle projection.
\end{lemma}
\begin{proof}
The line bundle $\cO_{\bP(M_{\Hdg})}(1)$ is $p$-relatively ample and $L$ is $\pi$-relatively ample. So, for sufficiently large $b$, $\cO_{\bP(M_{\Hdg})}(1)\otimes p^*L^{\otimes b}$ is $\overline{\Pi}$-relatively ample. Hence there exist $a_0,b_0\geq 1$ such that $\cM:=\cO_{\bP(M_{\Hdg})}(a_0)\otimes p^*L^{\otimes b_0}$ is $\overline{\Pi}$-relatively very ample, that $\overline{\Pi}_*\cM$ is a vector bundle over $S$, and that $\overline{\Pi}^*\overline{\Pi}_*\cM\rightarrow \cM$ is surjective. This defines a closed immersion of $\bP(M_{\Hdg})$ into the projective bundle of $\overline{\Pi}_*\cM$. Twisting $\overline{\Pi}_*\cM$ by $\omega^{\otimes c_0}$ for a sufficiently large $c_0\geq 1$, we can ensure that $\overline{\Pi}_*\cM\otimes \omega^{\otimes c_0}$ is generated by global sections, which defines a closed immersion of the projective bundle of $\overline{\Pi}_*\cM$ into $\bP^N\times S$ for some $N$. The composition of these two closed immersions is the desired closed immersion.
\end{proof}

Now fix a smooth connected projective curve $B$ of genus $\beta$ over $\bC$ and a morphism $f:B\rightarrow S$. Consider a torsion section $P:B\rightarrow \cA_g|_B$ and its lift $P^\nat:B\rightarrow \cA_g^\nat|_B$. We have the following bound on the degree of $P^\nat$ under the above projective embedding.

\begin{lemma}\label{lem:ht}
  With notation as above, we have
  \[\deg\left((P^\nat)^*\iota^*\pr_1^*\cO_{\bP^N}(1)\right)\leq c_0 g\beta.\]
\end{lemma}
\begin{proof}
  It suffices to compute 
  \[\deg\left((P^\nat)^*\cO_{\bP(M_{\Hdg})}(a_0)\right)+\deg\left((P^\nat)^*p^*L^{\otimes b_0}\right)+ \deg\left((P^\nat)^*\overline{\Pi}^*\omega^{\otimes c_0}\right).\]
  The first term vanishes because $P^\nat$ lands in $\cA_g^\nat$ and $\cO_{\bP(M_{\Hdg})}(a_0)$ is trivial there. The second term also vanishes because it computes the N\'eron--Tate height of $P$, which is zero. The third term is equal to $c_0\deg(f^*\omega)$, and is bounded by $c_0g\beta$ by Deligne's Arakelov inequality \cite{Del87,VZ04}.
\end{proof}
\subsection{Affine charts and differential systems}
We now write the $D$-group structure on $\cA_g^\nat$ in coordinates.
\subsubsection{Charts on the base}
Fix a finite affine cover $S=\bigcup_{\kappa\in I}S_\kappa$ and choose a sufficiently large integer $\nu$ such that there are closed embeddings $S_\kappa\hookrightarrow \bA^\nu$ for all $\kappa\in I$. Denote the coordinate functions of the $\kappa$-th embedding by $s_{\kappa,1},\dots,s_{\kappa,\nu}$.
\subsubsection{Charts on the universal vectorial extension}
Let $X_0,\dots,X_N$ be the homogeneous coordinates on $\bP^N$. Consider the standard affine opens $\{X_\ell\neq0\}\subset \bP^N$. The sets
\[X_{\kappa,\ell}=\iota(\bP(M_{\Hdg}))\cap \left(\{X_\ell\neq0\}\times S_\kappa\right)\subset \bA^N\times \bA^\nu\]
then form a finite affine cover of $\bP(M_{\Hdg})$, whose intersection with $\cA_g^\nat$ forms a finite affine cover of $\cA_g^\nat$. Concretely, after enlarging the index set if needed, we may assume that for each index $\alpha$ there are polynomials $Q^\alpha_1,\dots,Q^\alpha_{j_\alpha},G_\alpha\in\bC[s_1,\dots,s_\nu,x_1,\dots,x_N]$ such that, setting $Y_\alpha:=\{Q^\alpha_1=0,\dots,Q^\alpha_{j_\alpha}=0,G_\alpha\neq0\}$, the sets $Y_\alpha$ cover $\cA_g^\nat$. They are the underlying affine varieties of the affine differential systems to be introduced below.
\subsubsection{$D$-structure in coordinates}
Let $\cF\subset T_{\cA_g^\nat}$ be the $D$-structure. The differential of the structure map $\Pi:\cA_g^\nat\rightarrow S$ induces a short exact sequence
\[0\xrightarrow{\hphantom{\dd\Pi}} T_{\cA_g^\nat/S}\xrightarrow{\hphantom{\dd\Pi}} T_{\cA_g^\nat}\xrightarrow{\dd\Pi} \Pi^*T_S\xrightarrow{\hphantom{\dd\Pi}} 0,\]
where $T_{\cA_g^\nat/S}$ is the relative tangent bundle of $\cA_g^\nat$ over $S$. Since $\dd\Pi$ induces an isomorphism $\cF\cong \Pi^*T_S$, the above short exact sequence splits, so there is a direct sum decomposition $T_{\cA_g^\nat}\cong T_{\cA_g^\nat/S}\oplus \Pi^*T_S$. Dualizing, we get a direct sum decomposition $\Omega^1_{\cA_g^\nat}\cong \Omega^1_{\cA_g^\nat/S}\oplus \Pi^*\Omega^1_S$, and there is a projection $\varrho:\Omega^1_{\cA_g^\nat}\rightarrow \Pi^*\Omega^1_S$. 

A morphism $\sigma:U\rightarrow \cA_g^\nat$ can be viewed as a section of the base-changed family $\cA_g^\nat\times_S U$ along the morphism $\Pi\circ \sigma:U\rightarrow S$. Then $\sigma$ is horizontal for this new family if and only if
\begin{equation}\label{eq:hor}
  \sigma^*(\eta)=\sigma^*(\varrho(\eta))
\end{equation}
for all local sections $\eta$ of $\Omega^1_{\cA_g^\nat}$. We now write this condition in terms of coordinates.

We work on the affine chart $Y_\alpha$ corresponding to the chart $S_\kappa$ of the base. The module of differentials $\Omega^1_{Y_\alpha}$ is generated by $\dd s_{\kappa,1},\dots,\dd s_{\kappa,\nu},\dd x_1,\dots,\dd x_N$. The projection $\varrho$ is the identity on the $\dd s_{\kappa,i}$, and there are regular functions $a^\alpha_{j,k}$ on $Y_\alpha$ such that
\[\varrho(\dd x_j)=\sum_{k=1}^\nu a^\alpha_{j,k}\,\dd s_{\kappa,k}.\]
Replacing $G_\alpha$ by a suitable power, we may assume that $a^\alpha_{j,k}=A^\alpha_{j,k}/G_\alpha$ for some $A^\alpha_{j,k}\in \bC[s,x]$.
Then \eqref{eq:hor} holds in this chart if and only if
\[\dd(x_j\circ \sigma)=\sum_{k=1}^\nu \frac{A^\alpha_{j,k}}{G_\alpha}(s\circ\sigma,x\circ\sigma)\dd (s_{\kappa,k}\circ\sigma)\]
for all $j$.

\subsubsection{Pulling back to a curve}
Now we assume that $f:B\rightarrow S$ is a morphism from a smooth connected projective curve. Let $K=\bC(B)$ be the function field of $B$. Let $t\in \bC(B)$ be the non-constant function fixed in Section~\ref{sec:count} and consider the derivation $\del$ on $K$ such that $\del(t)=1$, making $(K,\del)$ a differential field.

The affine open cover we chose for $\cA_g^\nat$ becomes an affine open cover of $A^\nat:=\cA_g^\nat\times_S K$, obtained by pulling the universal family back to $B$ and taking the generic fiber. We say that an index $\alpha$ for a chart is \textbf{relevant} if the resulting chart for $A^\nat$ is non-empty.

Fix a relevant index $\alpha$ corresponding to the chart $S_\kappa$ of the base, set $s^f_j=s_{\kappa,j}\circ f\in K$, and define polynomials in $K[x]$ by
\[Q^{\alpha,f}_j(x)=Q^\alpha_j(s^f,x),\qquad G^{\alpha,f}(x)=G_\alpha(s^f,x),\qquad F^{\alpha,f}_j(x)=\sum_{k=1}^\nu A^\alpha_{j,k}(s^f,x)\,\del s^f_k.\]
Then we get the affine differential system 
\[\cY^{\alpha,f}=\left(Q^{\alpha,f}_1,\dots,Q^{\alpha,f}_{j_\alpha};\ G^{\alpha,f};\ F^{\alpha,f}_1,\dots,F^{\alpha,f}_N\right).\]
For a rational section $\sigma$ of $\cA_g^\nat$ over a non-empty open subset $B^\circ\subset B$, we set $y_i=x_i\circ \sigma\in K$. Then the horizontal condition becomes
\[\dd y_i=\sum_{k=1}^\nu \frac{A^\alpha_{i,k}(s^f,y)}{G_\alpha(s^f,y)}\,\dd s^f_k.\]
Dividing both sides by $\dd t$, we get 
\[\del y_i=\frac{F^{\alpha,f}_i}{G^{\alpha,f}}(y).\]
Hence horizontal sections of $\cA_g^\nat$ over an open subset of $B$ correspond to solutions of the affine differential system $\cY^{\alpha,f}$ in $K$. By Lemma~\ref{lem:extend}, these correspond to horizontal sections of $\cA_g^\nat$ over $B$ itself.

\section{Proof of the main theorem}

\subsection{Case: principally polarized and with level structures}
We first treat the case where $\cA\rightarrow B$ is a traceless, principally polarized abelian scheme of relative dimension $g$ with a level-$3$ structure, over a smooth connected projective curve $B$ over $\bC$. We denote the genus of $B$ by $\beta$ and the generic fiber of $\cA$ by $A$, an abelian variety with everywhere good reduction over $K=\bC(B)$.
 
This abelian scheme corresponds to a morphism $f:B\rightarrow A_{g,3}$. Consider the charts from the previous section and let $D$ be the maximal degree in $x$ of all the polynomials $Q^\alpha_1,\dots,Q^\alpha_{j_\alpha},G_\alpha,A^\alpha_{j,k}$ for all $\alpha$. This is a constant depending only on $g$. Let $P\in A(K)_\tor$ be a rational torsion point and choose a relevant index $\alpha$ for $f$ whose corresponding chart of $A^\nat$ contains $P^\nat$.

We are going to bound the number of such rational torsion points by the number of solutions of the affine differential system $\cY^{\alpha,f}$ in $K$. By Lemma~\ref{lem:ht}, the lifts of the points of $A(K)_\tor$ have coordinates of height at most $c_0g\beta$. We now check the conditions of Theorem~\ref{thm:count}.

\begin{enumerate}
  \item The affine variety underlying $\cY^{\alpha,f}$ is of pure dimension $2g$, because it is a non-empty Zariski open subset of $A^\nat$. 
  \item The set of solutions of $\cY^{\alpha,f}$ in $K$ is finite by the following lemma.
\end{enumerate}
\begin{lemma}\label{lem:fin}
Let $\cA\rightarrow B$ be a traceless abelian scheme over a smooth connected projective complex curve. Then the set of horizontal sections of $\cA^\nat$ is finite.
\end{lemma}
\begin{proof}
  Fix a base point $b\in B$ and let $\Gamma:=\pi_1(B,b)$ be the fundamental group of $B$. Put $\bV:=\H_1(\cA_b,\bZ)$. Horizontal sections of $\cA^\nat$ correspond to $\Gamma$-invariant elements in the fiber $\cA_b^\nat\cong \bV_\bC/\bV=\bV_\bR/\bV\times i\bV_\bR$. By Deligne's theorem of the fixed part \cite[Corollaire~4.1.2, Rappel~4.4.3]{Del71}, $\bV_\bQ^\Gamma$ is a sub-$\bQ$-Hodge structure of $\bV_\bQ$, which is identified with the $\bQ$-Hodge structure of the trace of $A$. Since $A$ is traceless, we have $\bV_\bQ^\Gamma=0$ and hence $(i\bV_\bR)^\Gamma=0$. Now the Lie algebra of $(\bV_\bR/\bV)^\Gamma$ is $\bV_\bR^\Gamma$, again zero. So $(\bV_\bR/\bV)^\Gamma$ is finite.
\end{proof}

Let $m$ be the total number of indices. Applying Theorem~\ref{thm:count} to each relevant chart, we get
\begin{align*}
\#A(K)_\tor&\leq m\frac{E_{2N,2N-2g}}{(2N)!}\,(D+1)^{2N-2g}\,(4D)^{2g}\,(c_0g\beta+\beta+1)^{4g}\\
&\leq m\frac{E_{2N,2N-2g}}{(2N)!}\,(D+1)^{2N-2g}\,(4D)^{2g}\,(c_0g+1)^{4g}\,(\beta+1)^{4g}\\
&=: d_0(g)(\beta+1)^{4g}
\end{align*}
for a constant $d_0(g)$ depending only on $g$.
\subsection{The general case}
Now fix an arbitrary traceless abelian variety $A$ of dimension $g$ over $\bC(B)$ with everywhere good reduction. Denote the extension of $A$ over $B$ by $\cA$. 

Fix a base point $b\in B$ and let $F=\im(\pi_1(B,b)\rightarrow \GL(\cA_b[3]))$ be the monodromy group. Pass to the finite \'etale Galois cover $B'\rightarrow B$ with Galois group $F$ corresponding to this homomorphism. We have $\#F\leq \#\GL_{2g}(\bF_3)$ and by the Riemann--Hurwitz formula we have $g(B')-1=\#F(g(B)-1)$. Let $K'=\bC(B')$ be the function field of $B'$.

The problem is that $A':=A_{K'}$ may not have trace zero. To remedy this, we need a slight variation of Lemma~\ref{lem:fin}. Let $C:=\Tr_{K'/\bC}A'$ be the $K'/\bC$-trace of $A'$; we view $C_{K'}$ as an abelian subvariety of $A'$. Let $g_1$ be the dimension of $C$.

\begin{lemma}\label{lem:trace}
  We have $\#A(K)_\tor\leq(\#F)^{2g_1}\cdot\#(A'/C_{K'})(K')_\tor$.
\end{lemma}
\begin{proof}
Let $\cA':=\cA\times_BB'$, let $b'\in B'$ be a preimage of $b$, and put $\Gamma=\pi_1(B,b)$ and $\Gamma'=\pi_1(B',b')$. Then $\Gamma'$ is a normal subgroup of $\Gamma$ with $\Gamma/\Gamma'=F$. Put $\bV:=\H_1(\cA'_{b'},\bZ)$, on which $\Gamma$ acts through the isomorphism $\H_1(\cA'_{b'},\bZ)\cong \H_1(\cA_{b},\bZ)$. Let $A'':=A'/C_{K'}$ and let $\cA''$ be its extension to an abelian scheme over $B'$. Put $\bU:=\H_1(C,\bZ)$. We have $\bU=\bV^{\Gamma'}$ and hence it is stable under $\Gamma$ because $\Gamma'$ is a normal subgroup of $\Gamma$. Put $\bV''=\H_1(\cA''_{b'},\bZ)$, which also has a $\Gamma$-action.

   We have an exact sequence
  \[0\longrightarrow\bU_\bQ/\bU\longrightarrow\bV_\bQ/\bV\longrightarrow\bV''_\bQ/\bV''\longrightarrow0\]
  of the torsion points of the fibers of $C$, $\cA'$ and $\cA''$. Taking $\Gamma$-invariants, we get an exact sequence
  \[0\longrightarrow(\bU_\bQ/\bU)^{F}\longrightarrow A(K)_\tor\longrightarrow (\bV''_\bQ/\bV'')^\Gamma \subset A''(K')_\tor.\]
  It remains to show that the first term has at most $(\#F)^{2g_1}$ elements.

  Let $u\in\bU_\bQ$ be an element whose class modulo $\bU$ is $F$-invariant. The element $\sum_{\gamma\in F}\gamma u$ lies in $\bV_\bQ^\Gamma$, which is zero because $A$ is traceless. On the other hand, $\gamma u-u\in\bU$ for all $\gamma\in F$. Hence $\#F\cdot u\in\bU$. So $(\bU_\bQ/\bU)^{F}$ is contained in the $\#F$-torsion of $\bU_\bQ/\bU$, which has $(\#F)^{\operatorname{rk}\bU}=(\#F)^{2g_1}$ elements.
\end{proof}

Now consider $Z:=(A''\times (A'')^\dt)^4$, of dimension $8(g-g_1)$. By Zarhin's trick it admits a principal polarization. $Z$ is traceless and its $3$-torsion is constant, so it admits a level-$3$ structure. Applying the result of the previous subsection to $Z$ over $B'$, we get
\[\left(\#A''(K')_\tor\right)^4\leq\#Z(K')_\tor\leq d_0(8(g-g_1))\,(g(B')+1)^{32(g-g_1)}.\]
Since $g(B')+1\leq\#F\cdot(g(B)+1)$, Lemma~\ref{lem:trace} gives
\begin{align*}
\#A(K)_\tor&\leq(\#F)^{2g_1+8(g-g_1)}\,d_0(8(g-g_1))^{1/4}\,(g(B)+1)^{8(g-g_1)}\\
&\leq c(g)(g(B)+1)^{8g},
\end{align*}
where $c(g):=(\#\GL_{2g}(\bF_3))^{8g}\max_{1\leq h\leq g}d_0(8h)^{1/4}$.
\makeatletter\let\sectionname\@empty\makeatother % keep "Appendix" off the References heading

\bibliographystyle{amsalpha}
\bibliography{refs}
\end{document}